\documentclass{article}

\usepackage{amssymb,amsmath,amsthm,nicematrix,mathtools,url,authblk} 
\title{The Smallest Non-Representable Delta-Matroids}

\author[1]{Steven Noble\thanks{s.d.noble@leeds.ac.uk}}
\author[2]{Seymour Williams
\thanks{seymour\_w2009@yahoo.com}}
\affil[1]{University of Leeds, Woodhouse Lane, Leeds, LS2 9JT, United Kingdom}
\affil[2]{Birkbeck, University of London, Malet Street, London, WC1E 7JL, United Kingdom}

\newcommand{\bF}{\mathbb F}
\newtheorem{theorem}{Theorem}[section]
\newtheorem{lemma}[theorem]{Lemma}
\newtheorem{proposition}[theorem]{Proposition}
\DeclareMathOperator{\Ev}{Ev}
\begin{document}

\maketitle

\begin{abstract}
We describe the smallest non-representable delta-matroids
and the smallest non-representable even delta-matroids.

    We show that there are two even delta-matroids with six elements that are not representable over any field by a skew-symmetric matrix
 and six delta-matroids with four elements that are not representable over any field by a symmetric matrix. In both cases, we present the results of a computer search showing that
    any other non-representable example must have strictly more elements.
\end{abstract}    

\textbf{Keywords: } delta-matroid, representability\\ 

\textbf{MSC2020: } 05B35

\section{Introduction}
Delta-matroids generalize matroids. (See the next section for relevant definitions.) One of the most well-studied classes of matroids is the class of representable matroids. A significant proportion of matroid theory research aims to characterize which matroids are representable and over what fields.
As delta-matroids have a notion of representability which is consistent with that of matroids, in the sense that every representable matroid is also representable when considered as a delta-matroid, it is natural to ask questions about representable delta-matroids similar to those that are studied for matroids.

Although only an asymptotically tiny proportion of matroids are representable~\cite{Nelson}, the smallest non-representable matroids have eight elements. 
The first known example of such a matroid was the Vamos matroid~\cite{Oxley}, described in unpublished work of Vamos refuting a conjecture of Ingleton~\cite{Ingleton}, who suggested that the smallest non-representable matroid had nine elements. At about the same time Fournier~\cite{Fournier} proved that matroids with at most eight elements, except possibly some with eight elements and rank four, are representable. A more recent computer search~\cite{Mayhew+Royle} has shown that up to isomorphism there are $44$ non-representable matroids with eight elements. 

Even delta-matroids form an important subclass of delta-matroids, which seem to have more properties in common with matroids than delta-matroids in general. 
As we make precise in the next section, there are vastly more even delta-matroids than matroids and vastly more delta-matroids than even delta-matroids. 
 So one might expect the smallest non-representable delta-matroids to have fewer elements than the smallest non-representable matroids. 

In this note, we report that every even delta-matroid with at most five elements is representable by both a symmetric matrix and a skew-symmetric matrix
over a small finite field
and that, up to equivalence, all but two even delta-matroids with six elements are representable by a skew-symmetric matrix over a small finite field and all but three even delta-matroids with six elements are representable by a symmetric matrix over a small finite field. In either case we prove that the two or three exceptional cases are not representable over any field. 

We also report that every delta-matroid with at most three elements is representable by a symmetric matrix over some finite field
and that, up to equivalence, all but six delta-matroids with four elements are representable by a symmetric matrix with entries from a small finite field. We  prove that none of the six exceptional cases is representable over any field. 

\begin{table}[ht]
\centering
    \begin{tabular}{c|ccccccc}
    $n$   & 0 & 1 & 2 & 3 & 4 & 5 & 6 \\ \hline
    $m_n$ & 1 & 2 & 4 & 8 & 17& 38 & 98\\
    $e_n$ & 1 & 2 & 5 & 14 & 53 & 298 & 5256\\
    $d_n$ & 1 & 3 & 11 & 55 & 583 & 58806 & ?\\
    \end{tabular}
\caption{The numbers of small non-isomorphic matroids and delta-matroids.}
    \label{tab:numbers}
\end{table}

This work was motivated by a question of Alex Fink~\cite{Fink}, who asked us whether all even delta-matroids with six elements are representable. Both the computational methods used to find representations and the proofs required for non-representability are relatively straightforward. Nevertheless, we believe that it is important to document the smallest non-members of these classes of delta-matroids as the classes are so frequently given as examples of delta-matroids. 

\section{Definitions}

We shall require no knowledge of matroids other than for setting context, but for more information see~\cite{Oxley}. 

Delta-matroids were independently introduced in the mid-1980s by several authors: Bouchet in~\cite{Bouchet:greedysym}, where he coined the term delta-matroid, Dress and Havel in~\cite{Dress+Havel}, under the name of metroids, and Chandrasekaran and Kabadi in~\cite{Chandra+Kabadi}, under the name of pseudo-matroids.
Delta-matroids are equivalent to Bouchet's $2$-matroids~\cite{BouchetMM1}, which he originally called symmetric matroids and which up to a minor difference in their usual exposition, are the same objects as Lagrangian matroids, an important class of Coxeter matroids~\cite{Coxeterbook}. 

A \emph{delta-matroid} $D$ is a pair $(E,\mathcal{F})$, where $E$ is a (possibly empty) finite set, called the \emph{element set}, and $\mathcal{F}$ is a non-empty collection of subsets of $E$, satisfying the
\emph{delta-matroid symmetric
  exchange axiom}:
\begin{quote}
  (SE) \
  for all triples $(X,Y,u)$ with $X$ and $Y$ in $\mathcal{F}$
  and $u$ in $X\triangle Y $, there is a $v$ in $X\triangle Y$ (perhaps
  $u$ itself) such that $X\triangle \{u,v\}\in \mathcal{F}$.
\end{quote}
The members of $\mathcal{F}$
are called \emph{feasible sets}.  
It follows from the definition that 
every matroid may be regarded as a delta-matroid whose feasible sets are the bases of the matroid. Moreover, the collection of feasible sets of a delta-matroid is the collection of bases of a matroid if and only if the feasible sets are equicardinal. Two delta-matroids are \emph{isomorphic} if there is a bijection between their element sets preserving feasibility.

Twisting, introduced by Bouchet in~\cite{Bouchet:greedysym}, is one of the fundamental operations of delta-matroid theory.
Let $D=(E,{\mathcal{F}})$ be a delta-matroid.
For a subset $A$ of $E$, the  \emph{twist} of $D$ with respect to $A$, denoted by $D\ast A$, is given by $(E,\{X\bigtriangleup A :  X\in \mathcal{F}\})$.
We say that two delta-matroids are \emph{equivalent} if one is isomorphic to a twist of the other.

A delta-matroid is \emph{even} if the sizes of all its feasible sets have the same parity. Clearly if a delta-matroid is even, then every equivalent delta-matroid is also even. 

There are vastly more even delta-matroids than matroids, and in turn, vastly more delta-matroids than even delta-matroids. Table~\ref{tab:numbers} shows that this becomes apparent even for small numbers of elements. Here $m_n$, $e_n$ and $d_n$ denote the numbers of pairwise non-isomorphic matroids, even delta-matroids, and delta-matroids, respectively, with the values of $m_n$ coming from~\cite{Blackburn+Crapo+Higgs}.
As far as we know, the value of $d_6$ is not known, but the number of labelled delta-matroids on a set of $6$ elements is $2746801811279$~\cite{Funk+Mayhew+Noble}, giving $d_6 \geq 3\times 10^9$.

Asymptotic results concerning the numbers of matroids and delta-matroids are known. 
Let $\hat d_n$ and $\hat e_n$ denote, respectively, the number of labelled delta-matroids and even delta-matroids 
with element set $\{1,\ldots,n\}$. The following enumerative results are from~\cite{Funk+Mayhew+Noble}. All logarithms are binary. 

\begin{theorem}~
\begin{enumerate}
\item $n-1 < \log\log \hat d_n \leq n-1 +0.369$.
\item $n-\log n -1 \leq \log \log \hat e_n  \leq n-\log n +O(\log\log n)$.
\end{enumerate}
\end{theorem}
For comparison, Bansal, Pendavingh and van der Pol~\cite{Bansal+Rudi} have shown that
\[ n -\frac 32 \log n + \frac 12 \log\frac 2 \pi - o(1) \leq \log \log \hat m_n \leq 
n -\frac 32 \log n + \frac 12 \log\frac 2 \pi + 1+  o(1),
\]
where $\hat m_n$ is the number of labelled matroids with element set $\{1,\ldots,n\}$. 

Given two delta-matroids $D_1=(E_1,\mathcal F_1)$ and $D_2=(E_2,\mathcal F_2)$ with $E_1\cap E_2=\emptyset$, their \emph{direct sum}, denoted by $D_1\oplus D_2$ has element set $E_1\cup E_2$ and collection of feasible sets $\{F_1\cup F_2:F_1\in \mathcal F_1, F_2\in\mathcal F_2\}$. It is easy to check that $D_1\oplus D_2$ is a delta-matroid. A delta-matroid is \emph{connected} if it cannot be expressed as the direct sum of two delta-matroids both having non-empty element sets. Suppose that $D_1$ and $D_2$ are delta-matroids with disjoint element sets $E_1$ and $E_2$, respectively. For $i=1,2$, let $A_i$ be a subset of $E_i$. Then 
\begin{equation} \label{eq:directsumtwist}
( D_1 \oplus D_2) *(A_1\cup A_2)
= (D_1 * A_1) \oplus (D_2 * A_2).\end{equation}
Thus a delta-matroid is connected if and only if all of its twists are connected. Moreover, $D_1 \oplus D_2$ is even if and only if $D_1$ and $D_2$ are even.

We now define representability of delta-matroids. We assume that the rows and columns of our matrices are indexed by some finite sets  $X$ and $Y$, respectively. 
We call such a matrix an $X\times Y$ matrix. Most of the time $X=Y$ and will be the element set of a delta-matroid, which we will often take to be $[n]=\{1,2,\ldots,n\}$.

For an $X\times Y$-matrix $A$ and subsets $X'$, $Y'$ of $X$ and $Y$ respectively, we define $A[X',Y']$ to be the submatrix of $A$ obtained by deleting rows indexed by elements of $X-X'$ and columns indexed by elements of $Y-Y'$. We write $A[X']$ for $A[X',X']$.

Given an $X\times X$-matrix $A$ with entries from a field $\bF$, we define $\mathcal F(A)$ to be the collection of subsets $X'$ of $X$ such that the matrix $A[X']$ is non-singular. By convention, $A[\emptyset]$ is always taken to be non-singular. 

Let $D$ be a delta-matroid $(E,\mathcal F)$. We say that an $E\times E$ matrix $A$ with entries from a field $\bF$ is a \emph{representation} of $D$ over $\bF$ 
if $\mathcal F = \mathcal F(A)$. Not every matrix is the representation of a delta-matroid: for example, for $n\geq 3$ 
the permutation matrix of a cycle of length $n$ is not the representation of a delta-matroid. When $\mathcal F(A)$ is the set of feasible sets of a delta-matroid, we denote this delta-matroid by $D(A)$. 
A delta-matroid in which the empty set is feasible is called \emph{normal}. Notice that $D(A)$ is always normal. We say that a delta-matroid $D$ is \emph{representable} over $\bF$, if there is a delta-matroid $D'$ equivalent to $D$ and a matrix $A$ with entries from $\bF$ such that $D'=D(A)$.
Incorporating equivalence into the definition ensures that representable delta-matroids are not restricted to being normal.

An $X\times X$-matrix $A$ is \emph{symmetric} if for every distinct $x,y$ in $X$ we have $A_{x,y}=A_{y,x}$.
It is \emph{skew-symmetric} if $A_{x,x}=0$ for every $x$ in $X$, and for every distinct $x,y$ in $X$ we have $A_{x,y}=-A_{y,x}$. 

A delta-matroid $D$ is \emph{symmetric-representable over $\bF$}, respectively \emph{skew-representable over $\bF$}, if there is a delta-matroid $D'$ equivalent to $D$ and a matrix $A$ with entries from $\bF$ such that $D'=D(A)$ and $A$ is symmetric, respectively skew-symmetric. 

It is a well-known fact from linear algebra that every skew-symmetric matrix of odd order is singular, so every skew-representable delta-matroid is even.

Bouchet showed~\cite{Bouchet:rep} that whenever $A$ is either symmetric or skew-symmetric then $\mathcal F(A)$ is the collection of feasible sets of a delta-matroid. As a result, most of the interest in representability of delta-matroids concerns symmetric- or skew-representability.




For every normal delta-matroid $D$, there is at most one symmetric binary matrix $A$ such that $D=D(A)$, because the diagonal entries of $A$ are determined by the feasible sets of $D$ with one element and these together with the feasible sets containing two elements determine the off-diagonal entries of $A$. 

But this does not generally hold for other fields, because, for example, we can multiply a row and column of $A$ with the same index by a non-zero element of $\bF$ without changing the associated delta-matroid, nor whether the representing matrix is symmetric or skew-symmetric. 
We may exploit this observation, as follows, to modify a representing matrix so that some of its non-zero entries are equal to $1$, while preserving symmetry or skew-symmetry.
If $A$ is a symmetric or skew-symmetric $X\times X$-matrix with entries from a field $\bF$, we can construct a graph $G$ from $A$ with vertex set $X$ and edge $ij$ being present if and only if $A_{i,j}\ne 0$. We say that $G$ is the \emph{graph} of $A$. Then the following lemma is a straightforward adaptation of the discussion in~\cite[Chapter~6.4]{Oxley} to delta-matroid representations.

\begin{lemma}\label{lem:rep1s}
Let $A$ be a symmetric, respectively skew-symmetric, $[n]\times [n]$-matrix with entries from a field $\bF$. Let $G$ be the graph of $A$ and let $S$ be a set of edges of $G$, not containing any cycles. Then there is a symmetric, respectively skew-symmetric, $[n]\times [n]$-matrix $A'$ with entries from $\bF$ such that $D(A)=D(A')$ and for all $i,j$ with $i<j$ and $ij\in S$, we have $A'_{i,j}=1$.
\end{lemma}

Bouchet established the following fundamental result on representable delta-matroids in~\cite{Bouchet:rep}.
\begin{proposition}\label{prop:keyrep}
    Suppose that $D$ is a normal delta-matroid which is symmetric-representable, respectively skew-representable, over a field $\bF$. Then $D=D(A)$ for some symmetric matrix, respectively skew-symmetric matrix $A$, with entries in $\bF$.
\end{proposition}
The point of this result is that every normal, symmetric-representable or skew-representable delta-matroid may be obtained directly from an appropriate matrix without taking a twist. 

Suppose that $D_1$ and $D_2$ are delta-matroids with disjoint element sets $E_1$ and $E_2$, so that $D_1=D(A_1)$ and $D_2=D(A_2)$ for matrices $A_1$ and $A_2$ having entries in some field $\bF$. Then it is straightforward to check that 
\[ A = \begin{bNiceMatrix}[first-row,first-col]
& E_1 & E_2 \\
E_1 & A_1 & 0 \\
E_2 & 0 & A_2     
\end{bNiceMatrix} \]
satisfies $D_1\oplus D_2 = D(A)$. Thus, by Equation~\eqref{eq:directsumtwist}, we get the following easy lemma.
\begin{lemma}
Let $D_1$ and $D_2$ be delta-matroids. Then $D_1 \oplus D_2$ is symmetric-representable, respectively skew-representable, over $\bF$ if and only if $D_1$ and $D_2$ are symmetric-representable, respectively skew-representable, over $\bF$.
\end{lemma}

The notions of representability for matroids and skew-representability for even delta-matroids are compatible in the following sense. Suppose that $M$ is $\bF$-representable with representation 
\[ \begin{bNiceMatrix}[first-row,first-col]
    & B  & E-B \\
    B & I & A
\end{bNiceMatrix},\]
where $I$ is an identity matrix and $B$ is a basis of $M$.
Then it is straightforward to check that $M*B=D(A')$, where 
\[ A'= \begin{bNiceMatrix}[first-row,first-col]
    & B  & E-B \\
  B & 0  & A  \\
E-B & -A^T  & 0
\end{bNiceMatrix}.\]

\section{Representability of even delta-matroids}

In this section we state and prove our main result on even delta-matroids. Rinc\'on~\cite[Corollary~
4.6]{Rincon} showed that every even delta-matroid with at most $5$ elements is skew-representable over every algebraically closed field of characteristic zero. Using a computer search we can show that, up to equivalence, all but two even delta-matroids with at most six elements are skew-representable over $GF(2)$, $GF(3)$, $GF(5)$ or $GF(7)$. The code is freely available~\cite{code} and essentially proceeds by brute force but  
exploiting Lemma~\ref{lem:rep1s} to speed up the search.

For a finite set $X$, let $\Ev(X)$ denote the collection of all even-sized subsets of $X$. Now let
\begin{align*} \mathcal F_1 &= \Ev([6]) - \{\{1,2\}, \{3,4\}, \{5,6\}, \{1,2,3,4\}, \{3,4,5,6\}, \{1,2,5,6\}, [6]\}\\
\intertext{and}
\mathcal F_2 &= \Ev([6]) - \{\{1,4\}, \{2,3\}, \{2,4\}, \{5,6\}, \{3,4,5,6\}, \{1,2,5,6\}, [6]\}.\end{align*}
Finally let $D_1=([6],\mathcal F_1)$ and $D_2=([6],\mathcal F_2)$. It can be verified that both $D_1$ and $D_2$ are delta-matroids.

\begin{theorem}\label{thm:mainevenskew}
An even delta-matroid with at most six elements is skew-rep\-resent\-able 
if and only it is equivalent to neither $D_1$ nor $D_2$. \end{theorem}

\begin{proof}
We first prove that the normal delta-matroids $D_1$ and $D_2$ are not 
skew-representable over $\bF$ for any field $\bF$. By Proposition~\ref{prop:keyrep} it is enough to show that 
for $i=1,2$,
there is no skew-symmetric matrix $A$ with entries from $\bF$ such that $D_i=D(A)$. This will show that no delta-matroid equivalent to either $D_1$ or $D_2$ is representable.

Fix a field $\bF$ and suppose for contradiction that $D_1=D(A)$ for some skew-symmetric matrix $A$ with entries from $\bF$. Then for $i \ne j$, we have $A_{i,j} \ne 0$ if and only if $\{i,j\}$ is feasible. So $A$ has the following form, where for $i,j=1,2$, each of $a_{i,j}$, $b_{i,j}$ and $c_{i,j}$ is non-zero.
\[\begin{bNiceMatrix}[first-row,first-col]
  & 1 & 2 & 3 & 4 & 5 & 6 \\
1 & 0 & 0 & a_{1,1} & a_{1,2} & b_{1,1} & b_{1,2}\\
2 & 0 & 0 &  a_{2,1} & a_{2,2} & b_{2,1} & b_{2,2}\\ 
3 & -a_{1,1} & -a_{2,1
} & 0 & 0 & c_{1,1} & c_{1,2} \\
4 & -a_{1,2} & -a_{2,2} & 0 & 0 & c_{2,1} & c_{2,2} \\
5 & -b_{1,1} & -b_{2,1} & -c_{1,1} & -c_{2,1} & 0 & 0\\
6 & -b_{1,2} & -b_{2,2} & -c_{1,2} & -c_{2,2} & 0 & 0
\end{bNiceMatrix}.\]
As none of $\{1,2,3,4\}$, $\{1,2,5,6\}$ and $\{3,4,5,6\}$ is feasible, 
\[ \det \begin{bmatrix} 
a_{1,1} & a_{1,2} \\
a_{2,1} & a_{2,2} 
\end{bmatrix}
= \det \begin{bmatrix} 
b_{1,1} & b_{1,2} \\
b_{2,1} & b_{2,2} 
\end{bmatrix}
= \det \begin{bmatrix} 
c_{1,1} & c_{1,2} \\
c_{2,1} & c_{2,2} 
\end{bmatrix}
=0.
\]
Furthermore, by applying Lemma~\ref{lem:rep1s} we may assume that 
$b_{2,2}=b_{2,1}=c_{1,1}=a_{1,1}=a_{1,2}=1$. So we may assume that $A$ has the form
\[\begin{bNiceMatrix}[first-row,first-col]
  & 1 & 2 & 3 & 4 & 5 & 6 \\
1 & 0 & 0 & 1 & 1 & a & a\\
2 & 0 & 0 &  b & b & 1 & 1\\ 
3 & -1 & -b & 0 & 0 & 1 & c \\
4 & -1 & -b & 0 & 0 & d & cd \\
5 & -a & -1 & -1 & -d & 0 & 0\\
6 & -a & -1 & -c & -cd & 0 & 0
\end{bNiceMatrix}.\]
We have $\det A = (ab-1)^2(c-1)^2(d-1)^2$.
Now $[6]$ is infeasible so $\det A=0$, implying that either $ab=1$, $c=1$ or $d=1$. If $ab=1$, then the rows of $A$ indexed by $1$ and $2$ are linearly dependent but this is impossible because $\{1,2,3,5\}$ is feasible. If $c=1$, then the rows indexed by $5$ and $6$ are equal, and if $d=1$, then the rows indexed by $3$ and $4$, both of which are also impossible. Thus we have a contradiction and we conclude that $D_1$ is not representable over any field.

Now suppose for contradiction that $D_2=D(A)$ for some skew-symmetric matrix $A$ with entries from $\bF$. Then after repeatedly multiplying a row and a column by some non-zero element of $\bF$, we may assume that $A$ has the following form, where $a$ ,$b$, $c$, $d$, $e$ and $f$ are all non-zero
\[\begin{bNiceMatrix}[first-row,first-col]
  & 1 & 2 & 3 & 4 & 5 & 6 \\
1 & 0 & 1 & 1 & 0 & 1 & 1\\
2 & -1 & 0 & 0 & 0 & a & b\\ 
3 & -1 & 0 & 0 & 1 & c & d\\
4 & 0 & 0 & -1 & 0 & e & f\\
5 & -1 & -a & -c & -e & 0 & 0\\
6 & -1 & -b & -d & -f & 0 & 0
\end{bNiceMatrix}.\]
As neither of $\{1,2,5,6\}$ nor $\{3,4,5,6\}$ is feasible, 
\[ \det \begin{bmatrix} 
1 & 1 \\
a & b 
\end{bmatrix}
= \det \begin{bmatrix} 
c & d \\
e & f 
\end{bmatrix}
=0.
\]
So we may assume that $A$ has the following form, where $a$, $c$, $d$ and $k$ are all non-zero.
\[\begin{bNiceMatrix}[first-row,first-col]
  & 1 & 2 & 3 & 4 & 5 & 6 \\
1 & 0 & 1 & 1 & 0 & 1 & 1\\
2 & -1 & 0 & 0 & 0 & a & a\\ 
3 & -1 & 0 & 0 & 1 & c & d\\
4 & 0 & 0 & -1 & 0 & kc & kd\\
5 & -1 & -a & -c & -kc & 0 & 0\\
6 & -1 & -a & -d & -kd & 0 & 0
\end{bNiceMatrix}.\]
We have $\det A=(d-c)^2k^2a^2$. As $[6]$ is not feasible one of $d=c$, $k=0$ or $a=0$ holds. Having $c=d$ contradicts the feasibility of $\{1,2,5,6\}$, having $a=0$ contradicts the feasibility of $\{2,3,5,6\}$ and having $k=0$, contradicts the feasibility of $\{2,4,5,6\}$. So we conclude that $D_2$ is not representable over any field.

The remainder of the proof proceeds by computer search.
\end{proof}
The computer search shows that every skew-representable even delta-matroid with at most six elements is skew-representable over a field with at most seven elements. Table~\ref{tab:repcount} gives the number, up to equivalence, of connected, even delta-matroids with six elements that are skew-representable over various small fields. For comparison, there are $225$ connected, even delta-matroids with six elements, up to equivalence.  
The computer search also shows that if $S$ is a set of fields having at most $9$ elements, then every skew-representable, even delta-matroid with at most six elements is representable over some field in $S$ if and only if $S$ contains a field having characteristic two, a field having characteristic greater than two, and a field with at least seven elements. 

\begin{table}[ht]
\centering
    \begin{tabular}{c|ccccccc}
    Size of field   & 2 & 3 & 4 & 5 & 7 & 8 & 9 \\ 
    No. examples    &35&105&178&221&222&222&222
\end{tabular}
\caption{The numbers of skew-representable even delta-matroids with six elements up to equivalence.}
    \label{tab:repcount}
\end{table}

We now turn to representations of even delta-matroids by symmetric matrices.Table~\ref{tab:repcountsymm} gives the number, up to equivalence, of connected, even delta-matroids with six elements that are symmetric-representable over various small fields.

\begin{table}[ht]
\centering
    \begin{tabular}{c|ccccccc}
    Size of field   & 2 & 3 & 4 & 5 & 7 & 8 & 9 \\ 
    No. examples    &35&14&178&20&20&222&20
\end{tabular}
\caption{The numbers of symmetric-representable even delta-matroids with six elements up to equivalence.}
    \label{tab:repcountsymm}
\end{table}

A matrix with entries from a field of characteristic two having zeros on the diagonal is symmetric if and only if it is skew-symmetric, so the numbers of delta-matroids that are skew-representable and symmetric-representable over a field of characteristic two coincide. But the table suggests that 
for a field $\bF$ of odd characteristic,
there are far fewer even delta-matroids that are symmetric-representable over $\bF$ than even delta-matroids that are skew-representable over $\bF$. 
Up to equivalence the same $20$ even delta-matroids with $6$ elements are symmetric-representable over each of $GF(5)$, $GF(7)$, $GF(9)$.  
It turns out that there is a good reason for this as even delta-matroids that are symmetric-representable over a field of characteristic other than two are rather special. 

Let $D=(E,\mathcal F)$ be a normal even delta-matroid. Then the \emph{graph} of $D$ is defined to have vertex set $E$ and $xy$ is an edge if and only if $\{x,y\}\in \mathcal F$. 
Thus if $D=D(A)$ for some symmetric matrix $A$, then $A_{xy}\ne 0$ if and only if $xy$ is an edge of the graph of $D$. Geelen~\cite[Page 27]{Geelen} observed the following fact.

\begin{proposition}\label{prop:Geelen} 
If $D$ is a normal even delta-matroid such that $D=D(A)$ for a symmetric matrix $A$ with entries from a field with characteristic other than two, then the graph of $D$ is bipartite.
\end{proposition}

A minor rephrasing of a result of Bouchet~\cite[Corollary~4.2]{zbMATH04162894} gives the following characterization of normal delta-matroids whose graph is bipartite.

\begin{proposition}\label{prop:Bouchet}
A normal delta-matroid is equivalent to a matroid if and only if its graph is bipartite.    
\end{proposition}

Combining these two results gives a characterization of delta-matroids that are symmetric-representable over a field of characteristic other than two.

\begin{proposition}\label{prop:symmmatroidtwist}
Suppose that $D$ is an even delta-matroid that is symmetric-representable over a field of characteristic other than two. Then $D$ is equivalent to a matroid.
\end{proposition}

We now answer the question of precisely which even delta-matroids with at most six elements are symmetric-representable.
Let
\begin{multline*} \mathcal F_3 = \Ev([6])\\ {} - \{\{1,4\}, \{1,5\}, \{2,6\}, \{3,5\}, \{4,6\}, \{1,2,3,4\}, \{3,4,5,6\}, \{1,2,5,6\}, [6]\}\end{multline*}
and let $D_3=([6],\mathcal F_3)$. It can be verified that $D_3$ is a delta-matroid.

\begin{theorem}
An even delta-matroid with at most six elements is symmetric-representable 
if and only it is equivalent to neither $D_1$, $D_2$ nor $D_3$.  
\end{theorem}
\begin{proof}
Computer search shows that every delta-matroid with at most six elements other than those equivalent to either $D_1$, $D_2$ or $D_3$ is representable over $GF(8)$. 

For the converse, first note that the graphs of each of $D_1$, $D_2$ and $D_3$ contain a triangle. Thus by Proposition~\ref{prop:symmmatroidtwist} none of them is representable over any field with characteristic other than two. 

By Theorem~\ref{thm:mainevenskew}, 
there is no skew-symmetric matrix with entries from a field of characteristic two such that
$D_1=D(A)$ or $D_2=D(A)$. But skew-symmetry and symmetry coincide in characteristic two, so neither $D_1$ nor $D_2$ is symmetric-representable over a field of characteristic two. 

It remains to show that there is no symmetric matrix $A$ with entries from a field of characteristic two
such $D_3=D(A)$. Suppose, for contradiction, that $A$ is such a matrix. By Lemma~\ref{lem:rep1s}, we may assume that
\[ A= \begin{bNiceMatrix}[first-row,first-col]
  & 1 & 2 & 3 & 4 & 5 & 6 \\
1 & 0 & 1 & 1 & 0 & 0 & 1\\
2 & 1 & 0 & a & 1 & 1 & 0\\ 
3 & 1 & a & 0 & b & 0 & c\\
4 & 0 & 1 & b & 0 & d & 0\\
5 & 0 & 1 & 0 & d & 0 & e\\
6 & 1 & 0 & c & 0 & e & 0
\end{bNiceMatrix},\] where $a$, $b$, $c$, $d$ and $e$ are all non-zero.
We have 
\begin{align*} \det A[\{1,2,3,4\}] &= b^2+1,\\ 
\det A[\{1,2,5,6\}] &= e^2+1,\\ \det A[\{3,4,5,6\}]&= b^2e^2+c^2d^2.\end{align*}
Each of these determinants must be zero, as none of the corresponding sets is in $\mathcal F_3$. Thus the first two equations give $b=1$, $e=1$ and hence the third equation gives $c=d=1$. But then $\det(A)=a^2$ giving a contradiction as $a\ne 0$, but $[6] \notin \mathcal F_3$. This completes the proof. 
\end{proof}
The computer search also shows that if $S$ is a set of fields having at most $9$ elements, then every symmetric-representable even delta-matroid with at most six elements is representable over some field in $S$ if and only if $S$ contains $GF(8)$.

\section{All delta-matroids}

In this section we consider symmetric-representability of arbitrary delta-mat\-roids. (Recall that skew-representable delta-matroids are even.) We show that the smallest non-representable delta-matroids have four elements, and that up to equivalence there are precisely six examples of delta-matroids with four elements that are not representable by a symmetric matrix.

The following lemma shows that the small feasible sets of a delta-matroid mostly determine which entries of a representing matrix are zero. 
\begin{lemma}\label{lem:obsarb}
Let $A$ be a symmetric $[n]\times [n]$ matrix with entries from a field $\bF$, and let $\mathcal F$ be the collection of feasible sets of $D(A)$. 
\begin{enumerate}
    \item For $i$ in $[n]$, we have $\{i\}\in \mathcal F$ if and only if $A_{i,i}\ne 0$.
\item For distinct $i$ and $j$ in $[n]$ with at most one of $\{i\}$ and $\{j\}$ in $\mathcal F$, we have $\{i,j\} \in \mathcal F$ if and only if $A_{i,j}\ne 0$.
\item For distinct $i$ and $j$ in $[n]$,
if both $\{i\}$ and $\{j\}$ are in $\mathcal F$, but $\{i,j\}\notin \mathcal F$, then $A_{i,j}\ne 0$.
\end{enumerate}
\end{lemma}

We now define the six delta-matroids which will turn out to be the smallest non-representable examples. Let
\begin{align*}
\mathcal F_4 &= \{\emptyset, \{1\}, \{1, 2\}, \{1, 3\}, \{1, 4\}, \{2, 3\}, \{2, 4\}, \{3, 4\}
\}.\\
\mathcal F_5 &=\{\emptyset, \{1, 2\}, \{1, 3\}, \{1, 4\}, \{2, 3\}, \{2, 4\}, \{3, 4\}, \{1, 2, 3\}, \{1, 2, 4\}, \{1, 3, 4\}
\}.\\
\mathcal F_6 &=\{\emptyset,\{1\}, \{2\}, \{3\}, \{4\}, \{1, 2, 3\}, \{1, 2, 4\}, \{1, 3, 4\}, \{2, 3, 4\}\}.\\
\mathcal F_7 &=\{\emptyset,\{1\}, \{2\}, \{3\}, \{4\}, \{1, 2\}, \{1, 2, 3\}, \{1, 2, 4\}, \{1, 3, 4\}, \{2, 3, 4\}\}.\\
\mathcal F_8 &=\{\emptyset,\{1\}, \{2\}, \{3\}, \{4\}, \{1, 2\}, \{1, 3\}, \{1, 2, 3\}, \{1, 2, 4\}, \{1, 3, 4\}, \{2, 3, 4\}\}.\\
\mathcal F_9 &=\{\emptyset,\{1\}, \{2\}, \{2, 3\}, \{2, 4\}, \{3, 4\}, \{1, 2, 3\}, \{1, 2, 4\}, \{1, 3, 4\}
	\}.
\end{align*}
Now let $D_i=([4],\mathcal F_i)$, for $i=4,\ldots,9$. It may be verified that $D_i$ is a delta-matroid for each $i$. 

\begin{theorem}
A delta-matroid with at most $4$ elements is symmetric-represent\-able if and only if it is not equivalent to any of $D_4$, \ldots, $D_9$. 
\end{theorem}

\begin{proof}
Using a computer search we can show that every delta-matroid with at most $4$ elements is symmetric-representable if it is not equivalent to any of $D_4$, \ldots, $D_9$. 

By Proposition~\ref{prop:keyrep}, it remains to show that none of $D_4$, \ldots, $D_9$ is symmetric-representable.
Fix a field $\bF$.  

First, suppose for contradiction that $D_4=D(A)$, where $A$ is a symmetric $[4]\times [4]$-matrix with entries from $\bF$.
By combining Lemmas~\ref{lem:rep1s} and~\ref{lem:obsarb}, we 
may assume that 
\[A=\begin{bNiceMatrix}[first-row,first-col]
&1&2&3&4\\
1&x&1&1&1\\
2&1&0&a&b\\
3&1&a&0&c\\
4&1&b&c&0
\end{bNiceMatrix},
\]
for some $x$, $a$, $b$, $c$ in $\bF-\{0\}$.
We have $\{2,3,4\}\notin \mathcal F_4$, so $0=\det A[\{2,3,4\}]=2abc$, which implies that $\bF$ has characteristic two. But then, we have $\{1,2,3\}\notin \mathcal F_4$, so $0=\det A[\{1,2,3\}]=2a-xa^2 \ne 0$ if $\bF$ has characteristic two, giving a contradiction. Thus $D_4$ is not representable over any field.

Second, suppose for contradiction that $D_5=D(A)$, where $A$ is a symmetric $[4]\times [4]$-matrix with entries from $\bF$.
By combining Lemmas~\ref{lem:rep1s} and~\ref{lem:obsarb}, we 
may assume that 
\[A=\begin{bNiceMatrix}[first-row,first-col]
&1&2&3&4\\
1&0&1&1&1\\
2&1&0&a&b\\
3&1&a&0&c\\
4&1&b&c&0
\end{bNiceMatrix},
\]
for some $a$, $b$, $c$ in $\bF-\{0\}$.
We have $\{2,3,4\}\notin \mathcal F_5$, so $0= \det A[\{2,3,4\}]=2abc$, which implies that $\bF$ has characteristic two. But then, we have $\{1,2,3\}\in \mathcal F_5$, but $\det A[\{1,2,3\}]=2a = 0$ if $\bF$ has characteristic two, giving a contradiction. Thus $D_5$ is not representable over any field.

Third, suppose for contradiction that $D_6=D(A)$, where $A$ is a symmetric $[4]\times [4]$-matrix with entries from $\bF$.
By combining Lemmas~\ref{lem:rep1s} and~\ref{lem:obsarb}, we 
may assume that 
\[A=\begin{bNiceMatrix}[first-row,first-col]
&1&2&3&4\\
1&w&1&1&1\\
2&1&x&a&b\\
3&1&a&y&c\\
4&1&b&c&z
\end{bNiceMatrix},
\]
for some $w$, $x$, $y$, $z$, $a$, $b$, $c$ in $\bF-\{0\}$. For $t\in \{2,3,4\}$, we have $\{1,t\}\notin \mathcal F_6$. Thus $wx=wy=wz=1$, giving $x=y=z$ and $w=x^{-1}$. As there are no feasible sets of size two, we also have $a^2=b^2=c^2=x^2$ giving $a=\pm x$, $b=\pm x$ and $c=\pm x$. If at least one of $a=x$, $b=x$ or $c=x$ holds, then at least one of the order three principal submatrices of $A$ has two identical columns and is consequently singular, giving a contradiction. Thus we may assume that $a=b=c=-x$, so
\[A=\begin{bNiceMatrix}[first-row,first-col]
&1&\phantom{-}2&\phantom{-}3&\phantom{-}4\\
1&x^{-1}&\phantom{-}1&\phantom{-}1&\phantom{-}1\\
2&1&\phantom{-}x&-x&-x\\
3&1&-x&\phantom{-}x&-x\\
4&1&-x&-x&\phantom{-}x
\end{bNiceMatrix},
\]

Now, as $\{2,3,4\} \in \mathcal F_6$, $0\ne \det A[\{2,3,4\}] = -4x^3$. Thus $\bF$ does not have characteristic two. On the other hand,
as $[4] \notin \mathcal F_6$, $0= \det A = -16x^2$, implying that $\bF$ has characteristic two and giving a contradiction.

Fourth, suppose for contradiction that $D_7=D(A)$, where $A$ is a symmetric $[4]\times [4]$-matrix with entries from $\bF$.
By combining Lemmas~\ref{lem:rep1s} and~\ref{lem:obsarb}, we 
may assume that 
\[A=\begin{bNiceMatrix}[first-row,first-col]
&1&2&3&4\\
1&w&a&b&1\\
2&a&x&c&1\\
3&b&c&y&1\\
4&1&1&1&z
\end{bNiceMatrix},
\]
for some $w$, $x$, $y$, $z$, $b$, $c$ in $\bF-\{0\}$ and $a\in \bF$ with $a^2\ne wx$. For $t\in \{1,2,3\}$, we have $\{t,4\}\notin \mathcal F_7$. Thus $wz=xz=yz=1$, giving $w=x=y$ and $z=w^{-1}$. As neither $\{1,3\}$ nor $\{2,3\}$ is feasible, we also have $b^2=c^2=w^2$ giving $b=\pm w$ and $c=\pm w$. 
If $b=w$ then 
 $A[\{1,3,4\}]$ is singular
 but this is impossible as
$\{1,3,4\}\in \mathcal F_7$.
Similarly if $c=w$ then 
 $A[\{2,3,4\}]$ is singular, but this is impossible as
$\{2,3,4\}\in \mathcal F_7$. Thus we may assume that \[A=\begin{bNiceMatrix}[first-row,first-col]
&\phantom{-}1&\phantom{-}2&\phantom{-}3&4\\
1&\phantom{-}w&\phantom{-}a&-w&1\\
2&\phantom{-}a&\phantom{-}w&-w&1\\
3&-w&-w&\phantom{-}w&1\\
4&\phantom{-}1&\phantom{-}1&\phantom{-}1&w^{-1}
\end{bNiceMatrix}.
\]

Now, as $\{2,3,4\} \in \mathcal F_7$, $0\ne \det A[\{2,3,4\}] = -4w$. Thus we may assume that $\bF$ does not have characteristic two. On the other hand,
as $[4] \notin \mathcal F_7$, $0= \det A = 8w(a-w)$. As $\bF$ does not have characteristic two, we must have $w=0$ or $w=a$. Both of these lead to a contradiction, the latter because $a^2\ne w^2$.

Next, suppose for contradiction that $D_8=D(A)$, where $A$ is a symmetric $[4]\times [4]$-matrix with entries from $\bF$.
By combining Lemmas~\ref{lem:rep1s} and~\ref{lem:obsarb}, we 
may assume that 
\[A=\begin{bNiceMatrix}[first-row,first-col]
&1&2&3&4\\
1&w&a&b&1\\
2&a&x&c&1\\
3&b&c&y&1\\
4&1&1&1&z
\end{bNiceMatrix},
\]
for some $w$, $x$, $y$, $z$, $c$ in $\bF-\{0\}$, $a\in \bF$ with $a^2\ne wx$, and $b\in \bF$ with $b^2 \ne wy$.
For $t\in \{1,2,3\}$, we have $\{t,4\}\notin \mathcal F_8$. Thus $wz=xz=yz=1$, giving $w=x=y$ and $z=w^{-1}$. As $\{2,3\}\notin \mathcal F_8$, we also have $c^2=w^2$ giving $c=\pm w$. 
If $c=w$ then 
 $A[\{2,3,4\}]$ is singular,
 but this is impossible as
$\{2,3,4\}\in \mathcal F_8$.
 Thus we may assume that \[A=\begin{bNiceMatrix}[first-row,first-col]
&1&\phantom{-}2&\phantom{-}3&4\\
1&w&\phantom{-}a&\phantom{-}b&1\\
2&a&\phantom{-}w&-w&1\\
3&b&-w&\phantom{-}w&1\\
4&1&\phantom{-}1&\phantom{-}1&w^{-1}
\end{bNiceMatrix}.
\]
Now, as $\{2,3,4\} \in \mathcal F_8$, $0\ne \det A[\{2,3,4\}] = -4w$. Thus we may assume that $\bF$ does not have characteristic two. On the other hand,
as $[4] \notin \mathcal F_8$, $0= \det A = -4(b-w)(a-w)$. As $\bF$ does not have characteristic two, we must have $w=a$ or $w=b$. Both of these lead to a contradiction.

Finally, suppose for contradiction that $D_9=D(A)$, where $A$ is a symmetric $[4]\times [4]$-matrix with entries from $\bF$.
By combining Lemmas~\ref{lem:rep1s} and~\ref{lem:obsarb}, we 
may assume that 
\[A=\begin{bNiceMatrix}[first-row,first-col]
&1&2&3&4\\
1&w&1&0&0\\
2&1&x&1&1\\
3&0&1&0&a\\
4&0&1&a&0
\end{bNiceMatrix},
\]
for some $w$, $x$ and $a$ in $\bF-\{0\}$.
As $\{1,2\}\notin \mathcal F_9$, we have $w=x^{-1}$. As $\{2,3,4\} \notin \mathcal F_9$, $0=\det A[\{2,3,4\}]=-xa^2+2a$. Thus $\bF$ does not have characteristic two. Because $[4]\notin \mathcal F_9$, we have
$0=\det A = 2aw$. As $aw\ne 0$, this implies that $\bF$ has characteristic two, giving a contradiction.

This completes the proof.
\end{proof}

The computer search shows that every connected, symmetric-representable delta-matroid with at most four elements is symmetric-representable over a field with at most five elements. Table~\ref{tab:repcount5} gives the number, up to equivalence, of connected, delta-matroids with four elements that are symmetric-representable over various small fields. For comparison, there are $60$ connected delta-matroids with four elements, up to equivalence.  
The computer search also shows that if $S$ is a set of fields having at most $9$ elements, then every symmetric-representable delta-matroid with at most four elements is representable over some field in $S$ if and only if $S$ contains fields with characteristic two and characteristic greater than two both of size at least four.

\begin{table}[ht]
\centering
    \begin{tabular}{c|ccccccc}
    Size of field   & 2 & 3 & 4 & 5 & 7 & 8 & 9 \\ 
    No. examples    &16&39&38&48&48&38&48
\end{tabular}
\caption{The numbers of symmetric-representable connected delta-matroids with four elements up to equivalence.}
    \label{tab:repcount5}
\end{table}

\section*{AI Declaration}
No use has been made of AI tools in either the derivation of the results, including the coding, or the writing of this paper. 

\bibliographystyle{plain}
\bibliography{refs}
\end{document}